\documentclass[11pt,reqno,a4paper]{amsart}
\usepackage[T1]{fontenc}
\usepackage{newtxtext}
\usepackage{mathtools}
\usepackage{newtxmath}
\usepackage{microtype}
\usepackage[centering,textwidth=153mm,textheight=233mm,headheight=14pt,headsep=16pt]{geometry}
\usepackage{booktabs,enumitem,needspace}
\usepackage{tikz}
\usetikzlibrary{arrows.meta,calc}
\usepackage{capt-of}
\definecolor{ink}{HTML}{192F46}
\definecolor{secondary}{HTML}{41556A}
\definecolor{hairline}{HTML}{A6B3BE}
\definecolor{wash}{HTML}{EFF3F6}
\definecolor{col1}{HTML}{175C9B}
\definecolor{col2}{HTML}{AF4617}
\definecolor{col3}{HTML}{006C5A}
\definecolor{col4}{HTML}{74418D}
\tikzset{
  papergraph/.style={line cap=round,line join=round,draw=ink,text=ink,
     font=\normalfont\small,>={Stealth[length=2mm,width=1.5mm]}},
  hub/.style={circle,fill=white,draw=ink,line width=.85pt,minimum size=6mm,
     inner sep=0pt,font=\normalsize},
  dotvertex/.style={circle,fill=white,draw=ink,line width=.85pt,
     minimum size=2.2mm,inner sep=0pt},
  major/.style={hub,fill=ink,text=white,minimum size=7mm},
  painted/.style={draw=col#1,line width=1.55pt},
  tag/.style={fill=white,inner sep=1.3pt,text=col#1,
     font=\small\bfseries,minimum height=10pt},
  gap/.style={ink,line width=1.15pt,dash pattern=on 3.0pt off 2.7pt},
  note/.style={font=\small,text=secondary,inner sep=1.4pt},
  panel/.style={font=\small\bfseries,text=ink,inner sep=1.4pt},
  guide/.style={hairline,line width=.55pt},
  implies/.style={->,secondary,line width=.8pt}}
\newcommand{\drawroute}[3]{\draw[painted=#3] (#1) -- node[tag=#3]{#3} (#2);}
\newcommand{\figref}[1]{Figure~\ref{#1}}
\newenvironment{diagram}{\par\addvspace{10pt}\noindent
  \begin{minipage}{\linewidth}\centering\small\setlength{\parindent}{0pt}}
  {\end{minipage}\par\addvspace{10pt}}
\newcommand{\figcaption}[2]{\par\vspace{3pt}\captionof{figure}{#2}\label{#1}}
\makeatletter
\renewcommand{\@settitle}{\begingroup\centering
  \fontsize{16}{19}\selectfont\bfseries\@title\par\endgroup}
\renewcommand{\@setauthors}{\begingroup\centering
  \vspace{11pt}{\large\authors\par}\vspace{3pt}
  {\normalfont\normalsize\AuthorAffiliation\par}\vspace{8pt}\endgroup}
\renewcommand{\@captionfont}{\normalfont\small}
\renewcommand{\@captionheadfont}{\normalfont\small\bfseries}
\renewcommand{\section}{\@startsection{section}{1}{\z@}
  {1.05\linespacing\@plus.3\linespacing}{.55\linespacing}
  {\normalfont\large\bfseries\centering}}
\makeatother
\usepackage[hidelinks,pdfencoding=auto,psdextra]{hyperref}
\usepackage{bookmark}
\hypersetup{pdftitle={Four colours suffice for strong majority edge colouring},
  pdfsubject={Graph theory, edge colouring},
  pdfkeywords={strong majority edge colouring, Kempe chains, rainbow sets}}
\hypersetup{pdfauthor={Dake Zhu}}
\newtheorem{theorem}{Theorem}
\newtheorem{lemma}[theorem]{Lemma}
\newtheorem{corollary}[theorem]{Corollary}
\newcommand{\K}{\mathcal K}
\newcommand{\Maj}{\operatorname{Maj}'}
\newcommand{\sect}[1]{Section~\ref{#1}}
\newcommand{\step}[1]{\par\addvspace{6pt}\noindent\textbf{#1.}\enspace\ignorespaces}
\setlist[enumerate]{label=\textup{(\roman*)},leftmargin=2.1em,itemsep=2pt,topsep=4pt,parsep=0pt}
\setlist[description]{leftmargin=1.5em,labelindent=0pt,itemsep=2pt,topsep=4pt,parsep=0pt,font=\normalfont\itshape}

\title[Strong majority edge colouring]{Four colours suffice for strong majority edge colouring}
\author{Dake Zhu}
\newcommand{\AuthorAffiliation}{Qiuzhen College, Tsinghua University, Beijing, China}
\date{}

\makeatletter
\AtBeginDocument{%
  \ifcsname r@sec:intro\endcsname\else
    \newlabel{sec:intro}{{1}{1}{Introduction}{section.1}{}}
    \newlabel{eq:goal}{{1}{1}{Introduction}{equation.1}{}}
    \newlabel{fig:open}{{1}{1}{Counting the colours around $e$. Colours $1$ and $2$ each attain the bound. The edge $e$ itself has colour $4$ and is excluded}{figure.1}{}}
    \newlabel{thm:main}{{1}{1}{}{theorem.1}{}}
    \newlabel{thm:plus}{{2}{2}{}{theorem.2}{}}
    \newlabel{eq:quota}{{2}{2}{}{equation.2}{}}
    \newlabel{eq:load}{{3}{2}{Introduction}{equation.3}{}}
    \newlabel{sec:reduction}{{2}{3}{A reduction to sets of at most four incidences}{section.2}{}}
    \newlabel{eq:end}{{4}{3}{A reduction to sets of at most four incidences}{equation.4}{}}
    \newlabel{eq:test}{{5}{3}{A reduction to sets of at most four incidences}{equation.5}{}}
    \newlabel{lem:inc}{{3}{3}{Incidence lemma}{theorem.3}{}}
    \newlabel{fig:link}{{2}{4}{The sets below each chain give the possible middle colours at its two ends. Changing the upper right edge from $1$ to $3$ removes the only common choice. The cross in (b) marks the edge with no available colour}{figure.2}{}}
    \newlabel{sec:links}{{3}{5}{Reducing the links to a matching}{section.3}{}}
    \newlabel{eq:state}{{6}{5}{Reducing the links to a matching}{equation.6}{}}
    \newlabel{lem:links}{{4}{5}{}{theorem.4}{}}
    \newlabel{sec:partial}{{4}{6}{An extremal partial colouring}{section.4}{}}
    \newlabel{eq:rank}{{7}{6}{An extremal partial colouring}{equation.7}{}}
    \newlabel{lem:slide}{{5}{6}{}{theorem.5}{}}
    \newlabel{eq:fan}{{8}{6}{}{equation.8}{}}
    \newlabel{lem:types}{{6}{7}{}{theorem.6}{}}
    \newlabel{fig:types}{{3}{7}{Numbers are degrees in $H$. Solid segments are coloured edges and dashed lines are blanks. In type III, using both colours missing at the centre makes the ends repeat distinct colours}{figure.3}{}}
    \newlabel{lem:neighbours}{{7}{7}{}{theorem.7}{}}
    \newlabel{lem:fork}{{8}{7}{}{theorem.8}{}}
    \newlabel{sec:odd}{{5}{8}{Choosing the type I blanks}{section.5}{}}
    \newlabel{lem:disjoint}{{9}{8}{}{theorem.9}{}}
    \newlabel{lem:opposite}{{10}{8}{Opposite edges}{theorem.10}{}}
    \newlabel{fig:opposite}{{4}{8}{The numbers below the vertices count missing colours, with $p,q\ge 1$. The blank moves from $vu$ to $uw$. It contributes to $Q$ before the move and ceases to do so afterwards}{figure.4}{}}
    \newlabel{lem:hall}{{11}{9}{}{theorem.11}{}}
    \newlabel{fig:rows}{{5}{9}{Moving the blank on a five-cycle with $A=\{1,2\}$. Crosses mark forbidden choices. The filled circles select $v_3v_4$, which will later receive colour $3$}{figure.5}{}}
    \newlabel{sec:II}{{6}{10}{Filling the remaining blanks}{section.6}{}}
    \newlabel{eq:expand}{{9}{10}{The effect of expanding a link}{equation.9}{}}
    \newlabel{fig:expand}{{6}{10}{Expanding the link at $z$ with $m=2$ and $p=3$. Only $z$ changes its missing colour. Reading the new path from $y$ gives the pattern of \figref {fig:link}(a)}{figure.6}{}}
    \newlabel{eq:arc}{{10}{10}{Dependencies among the blanks}{equation.10}{}}
    \newlabel{eq:rule}{{11}{10}{Dependencies among the blanks}{equation.11}{}}
    \newlabel{fig:passes}{{7}{11}{A path $i\to j\to k$ with $S=\{1,2,3\}$ and $\rho =4$. Only $x_j$ is designated. Both passes run from right to left. All exchanges take place between the two passes}{figure.7}{}}
    \newlabel{sec:local}{{7}{12}{Locally finite graphs}{section.7}{}}
    \newlabel{cor:local}{{12}{12}{}{theorem.12}{}}
    \newlabel{sec:uses}{{8}{13}{Potential applications}{section.8}{}}
    \newlabel{fig:parcels}{{8}{13}{A parcel network with eleven routes. Numbers denote carriers. Each bracket groups two routes, and the top group at each depot also includes $e$. Every group uses distinct carriers}{figure.8}{}}
    \bibcite{APS}{1}
    \bibcite{L4L}{2}
    \bibcite{Lean}{3}
    \bibcite{Erl}{4}
    \bibcite{Hall}{5}
    \bibcite{KKPW}{6}
    \bibcite{Mathlib}{7}
    \bibcite{PP}{8}
    \@namedef{r@tocindent0}{13.68748pt}
    \@namedef{r@tocindent1}{19.16248pt}
    \@namedef{r@tocindent2}{27.37495pt}
  \fi
}
\makeatother

\begin{document}

\begin{abstract}
In a strong majority edge colouring, no colour occurs on more than half
of the edges adjacent to any given edge. We prove that four colours
suffice for every finite simple graph in which no leaf has a neighbour
of degree two. This proves Conjecture~14 of Kalinowski et al.
The star $K_{1,4}$ shows that the bound is sharp.
In the same colouring, each colour occurs at most $\lceil d/3\rceil$
times at a vertex of degree $d\ne 2$. At each vertex of degree $d\ge 5$
one may prescribe up to $\lceil d/3\rceil$ disjoint sets of at most
three incident edges each and require distinct colours within each set.
We use Kempe exchanges and Hall's theorem to coordinate the choices
of uncoloured edges on odd cycles.
The results extend to locally finite graphs. Lean~4 proofs are included.
\end{abstract}

\maketitle

\section{Introduction}\label{sec:intro}

Let $G$ be a finite simple graph. For $e\in E(G)$, let $N(e)$ be the set
of other edges sharing an endpoint with $e$. An edge
colouring $\varphi$ is a \emph{strong majority edge colouring} if
\begin{equation}\label{eq:goal}
  2|\{f\in N(e):\varphi(f)=a\}|\le |N(e)|
  \qquad\text{for every edge $e$ and every colour $a$.}
\end{equation}
Adjacent edges may have the same colour. In \figref{fig:open}, $e$ has
$(3-1)+(4-1)=5$ neighbours, so a colour may occur at most twice among them.

\begin{diagram}
\begin{tikzpicture}[papergraph]
  \coordinate (u) at (0,0);
  \coordinate (v) at (2.1,0);
  \foreach \i/\x/\y in {a/-1.75/.86,b/-1.75/-.86,
                        c/3.85/1.03,d/4.25/0,f/3.85/-1.03}
    \coordinate (\i) at (\x,\y);
  \drawroute{u}{a}{1} \drawroute{u}{b}{2}
  \drawroute{v}{c}{1} \drawroute{v}{d}{2} \drawroute{v}{f}{3}
  \drawroute{u}{v}{4}
  \node[above] at (1.05,.16) {$e$};
  \foreach \i in {a,b,c,d,f} \node[dotvertex] at (\i) {};
  \node[hub] at (u) {$u$}; \node[hub] at (v) {$v$};
  \draw[guide] (4.89,-1.07) -- (4.89,1.07);
  \node[anchor=west,inner sep=0pt] at (5.54,0)
    {\renewcommand{\arraystretch}{1.12}\setlength{\tabcolsep}{5.2pt}
     \begin{tabular}{@{}lrrrr@{}}
     Colour $a$ & \textcolor{col1}{\textbf{1}} & \textcolor{col2}{\textbf{2}}
       & \textcolor{col3}{\textbf{3}} & \textcolor{col4}{\textbf{4}}\\
     \midrule
     At $u$, excluding $e$ & 1 & 1 & 0 & 0\\
     At $v$, excluding $e$ & 1 & 1 & 1 & 0\\
     \midrule
     Total in $N(e)$ & \textbf{2} & \textbf{2} & \textbf{1} & \textbf{0}
     \end{tabular}};
\end{tikzpicture}
\figcaption{fig:open}{Counting the colours around $e$. Colours $1$ and $2$ each
attain the bound. The edge $e$ itself has colour $4$ and is excluded.}
\end{diagram}

Following Kalinowski,
Kamyczura, Pil\'sniak and Wo\'zniak~\cite{KKPW}, call $G$
\emph{admissible} if no vertex of degree one has a neighbour of degree two.
An edge joining such vertices has exactly one neighbour, making
\eqref{eq:goal} impossible. Conversely, giving all edges distinct colours
works in every admissible graph, including graphs with isolated edges.
For admissible $G$ the least such number of colours is its
\emph{strong majority index} $\Maj(G)$.

Kalinowski et al.~\cite[Theorem~12 and Conjecture~14]{KKPW} proved the
upper bound of eight and conjectured that four suffice. Antoniuk, Prorok
and Salia~\cite[Theorems~2 and~4]{APS} reduced the bound to five, and to
four if no vertex has degree two or four. P\k{e}ka\l a and
Przyby\l o~\cite[Theorem~4]{PP} showed that three colours suffice for
graphs of minimum degree at least five.

\begin{theorem}\label{thm:main}
Every admissible finite simple graph $G$ satisfies $\Maj(G)\le 4$.
\end{theorem}

The bound is sharp. In $K_{1,4}$ any two edges occur together in a
neighbourhood of size three and hence must receive distinct colours.
Even $K_{3,4}$ requires four colours~\cite[Observation~9]{PP}.

For a vertex $v$ write $n_a(v)$ for the number of incident edges of
colour $a$. A set is \emph{rainbow} if its elements have distinct colours.
We prove the following stronger result.

\begin{theorem}\label{thm:plus}
Let $G$ be an admissible finite simple graph. At each vertex $v$ of
degree at least five, fix an integer $q_v$ satisfying
\begin{equation}\label{eq:quota}
             2q_v+1\le d(v)\le 3q_v
\end{equation}
and prescribe at most $q_v$ pairwise disjoint subsets of its incident
edges, each of size at most three. There is a strong majority edge
colouring with at most four colours such that
\begin{enumerate}
\item the incident edges at each vertex of degree three are rainbow,
\item at each vertex of degree four at least three colours occur, and
\item for $d(v)\ge5$, each prescribed set is rainbow and $n_a(v)\le q_v$ for all $a$.
\end{enumerate}
\end{theorem}

The prescriptions at the two ends of an edge are independent.
Since $2\lceil d/3\rceil<d$ for $d\ge5$, we may take
$q_v=\lceil d(v)/3\rceil$ in~\eqref{eq:quota}. This gives
\begin{equation}\label{eq:load}
              n_a(v)\le\lceil d(v)/3\rceil\qquad(d(v)\ne 2).
\end{equation}
For instance, at a vertex of degree nine, taking $q_v=3$ lets us
prescribe three triples. Taking $q_v=4$ lets us prescribe four disjoint
pairs if we allow a colour to occur four times.

The exception in~\eqref{eq:load} is necessary. In $C_5$, edges at distance two on the cycle
must differ in colour by~\eqref{eq:goal}. Imposing~\eqref{eq:load} at all
five vertices would also separate consecutive edges, forcing five colours.

\step{The main difficulty}
Consider first a graph in which every degree is three or four.
A proper four-edge colouring would suffice, since no colour could
then occur more than once at either end of an edge. Such a colouring
need not exist. For example, a colour class in a proper edge colouring
of $K_5$ contains at most two of its ten edges.
The two regular cases of Theorem~\ref{thm:main} follow
from~\cite[Propositions~15 and~21]{KKPW}.
Erlbacher~\cite{Erl} formalised the case of at most two vertices of
degree three, using a capacitated form of Hall's theorem in the
four-regular case.

Our starting point is a proper colouring of as many edges as possible.
When we fill an uncoloured edge we may have to repeat a colour at one
or both ends. The question is where these repetitions can be allowed.
The key case is an odd cycle on which we can move the uncoloured edge.
A local exchange (Lemma~\ref{lem:opposite}) gives enough freedom for
Hall's theorem to coordinate the choices on different cycles.

\step{Proof outline}
Sections~\ref{sec:reduction} and~\ref{sec:links} reduce the problem to
blocks of three or four incidences. We combine the vertex splitting
of~\cite[Theorem~12]{KKPW} with the paths through vertices of degree two
used in~\cite[Section~3]{APS}. A path of length three requires a joint
choice at its ends, which we encode by a link.

\sect{sec:partial} classifies the uncoloured components into three
types (\figref{fig:types}). \sect{sec:odd} treats the odd cycles, and
\sect{sec:II} coordinates the remaining choices. The proof of the
finite results ends there. \sect{sec:local} gives the compactness
argument. \sect{sec:uses} illustrates the bounds on two assignment
problems.

\Needspace{10\baselineskip}
\section{A reduction to sets of at most four incidences}\label{sec:reduction}

Use the palette $\K=\{1,2,3,4\}$. For an edge $e=xy$ let $h_x(e,a)$
count the edges of colour $a$ at $x$ other than $e$. By simplicity,
\eqref{eq:goal} is equivalent to
\begin{equation}\label{eq:end}
 h_x(e,a)+h_y(e,a)\le
    \left\lfloor\frac{d(x)+d(y)-2}{2}\right\rfloor .
\end{equation}

\step{The incidence lemma}
We shall split a high-degree vertex into smaller blocks and make
each block rainbow. A colour can then appear at most once per block.
To keep track of the two ends of an edge, we give each incidence its
own position.

Consider a finite family of disjoint \emph{blocks}, each with at most
four elements, called positions. We may pair positions in distinct blocks,
using each position at most once. The others are \emph{free}.
For a position $p$ in a block $X$, write $h_X(p,a)$ for the number of
other positions in $X$ of colour $a$. A pair joining $p\in X$ and
$t\in Y$ has one of three types.
\begin{description}
\item[Ordinary pair.] The two colours must agree.
\item[Tested pair.] The two colours must agree and, for every $a$,
\begin{equation}\label{eq:test}
        h_X(p,a)+h_Y(t,a)\le
        \begin{cases}
        3 &\text{if $|X|=|Y|=4$,}\\
        2 &\text{otherwise.}
        \end{cases}
\end{equation}
\item[Link.] Both blocks have size at most three. The two colours must
differ. There must be a \emph{middle colour} absent from both
$X\setminus\{p\}$ and $Y\setminus\{t\}$.
\end{description}
There is at most one tested pair between any two blocks. Every pair
between two blocks of size four must be tested. Other parallel pairs
are allowed.

\begin{lemma}[Incidence lemma]\label{lem:inc}
Every such system admits a colouring from $\K$ satisfying the pair
conditions in which every block of size at most three and every block
with a free position is rainbow. Each remaining block sees at least
three colours.
\end{lemma}

\begin{proof}[Proof of Theorems~\ref{thm:main} and~\ref{thm:plus} assuming Lemma~\ref{lem:inc}]
Call vertices of degree at least three \emph{terminals}. Give each
incidence at a terminal a position. At a vertex of degree three or four
these form one block. At each higher-degree vertex $v$ use $q_v$ blocks
of capacity three, placing each prescribed set in its own block. The
remaining incidences fit by~\eqref{eq:quota}. Discard empty blocks.
The block conditions now imply all the extra conclusions of
Theorem~\ref{thm:plus}.

\step{Constructing the pairs}
Colour isolated edges arbitrarily. Every other edge at a leaf goes
to a terminal, where its position is free. Set aside all leaf edges and all components
that are cycles. Partition the remaining edges into chains whose ends are
terminals and whose internal vertices have degree two. The two ends
may coincide. The length of a chain is its number of edges.
\begin{enumerate}
\item A single edge gives a tested pair.
\item For length two, use an ordinary pair unless both terminals have
degree four. In that case introduce a new two-position block and join
each end position by a tested pair to a different position of this block.
\item For length three, use a link if the terminals are distinct and
both end positions lie in blocks of size three. Otherwise introduce a
new two-position block and join the end positions to its two positions
by ordinary pairs.
\item For length at least four, leave both end positions free.
\end{enumerate}
By simplicity a chain of length two has distinct ends, and no two
single edges join the same terminals. Since each auxiliary block is
used once, no tested pairs are parallel. All pairs between blocks of
size four are tested. Lemma~\ref{lem:inc} now colours every edge
incident with a terminal.

\step{Edges between terminals and edges at leaves}
For two ends of degrees three or four, \eqref{eq:test} gives
\eqref{eq:end} directly. At any terminal $x$ of degree other than four,
$n_a(x)\le\lfloor(d(x)-1)/2\rfloor$. Adding these bounds suffices when
neither end has degree four. Suppose $d(x)\ge5$ and $d(y)=4$.
The required bound is $\lfloor d(x)/2\rfloor+1$, immediate if
$h_y(e,a)\le1$. If $h_y(e,a)=2$, \eqref{eq:test} excludes $a$ from all
other positions in the block of $e$ at $x$. Hence
\[
 h_x(e,a)+h_y(e,a)\le(q_x-1)+2\le\lfloor d(x)/2\rfloor+1.
\]
For a leaf edge we need at most $\lfloor(d(x)-1)/2\rfloor$ occurrences
at its terminal $x$. When $d(x)=4$ the free position makes the whole
block rainbow.

\step{Chains of length two}
When the end colours agree, the count in~\eqref{eq:end} at the edge
incident with $x$ is $n_a(x)\le\lfloor d(x)/2\rfloor$. For two terminals of degree four the two positions in the auxiliary
block have distinct colours. Each tested pair then gives exactly
the required bound two.

\step{Chains of length three}
The end colours differ, as required at the middle edge. For an end
edge $e$ at a terminal $x$, the middle colour must avoid
\[
             F(x,e)=\{a:h_x(e,a)=\lfloor d(x)/2\rfloor\}.
\]
This is sufficient since $n_a(x)\le\lfloor d(x)/2\rfloor$.
At degree four at most one colour repeats, so $|F(x,e)|\le1$.
If the block of $e$ has size $k\le3$, every colour in $F(x,e)$ occurs
elsewhere in that block. Indeed, even after deleting $e$ the colour
must occur in each block, since there are at most $\lfloor d(x)/2\rfloor$
blocks and each contributes at most once. Thus $|F(x,e)|\le k-1$.

A link supplies a middle colour avoiding both forbidden sets
(\figref{fig:link}). For
distinct terminals without a link these sets together have size at
most three. For coincident terminals $x$, some colour occurs fewer than
$\lfloor d(x)/2\rfloor$ times at $x$, since
$4\lfloor d(x)/2\rfloor>d(x)$. It works at both ends.

\begin{diagram}
\begin{tikzpicture}[papergraph]
  \foreach \shift/\topcol/\heading/\avail in
       {0/1/{(a) A compatible pair}/{\{3,4\}\cap\{2,3\}=\{3\}},
        7.12/3/{(b) An incompatible pair}/{\{3,4\}\cap\{1,2\}=\varnothing}}{
    \begin{scope}[xshift=\shift cm]
      \node[panel] at (1.92,1.23) {\heading};
      \coordinate (x) at (0,0); \coordinate (a) at (1.34,0);
      \coordinate (b) at (2.50,0); \coordinate (y) at (3.84,0);
      \coordinate (l) at (-1.05,.77); \coordinate (m) at (-1.05,-.77);
      \coordinate (r) at (4.89,.77);  \coordinate (s) at (4.89,-.77);
      \drawroute{x}{l}{1} \drawroute{x}{m}{2}
      \drawroute{y}{r}{\topcol} \drawroute{y}{s}{4}
      \drawroute{x}{a}{3} \drawroute{b}{y}{2}
      \ifnum\topcol=1
        \drawroute{a}{b}{3}
      \else
        \draw[gap] (a) -- node[fill=white,inner sep=1.5pt] {$\times$} (b);
      \fi
      \foreach \i in {l,m,r,s,a,b} \node[dotvertex] at (\i) {};
      \node[hub] at (x) {$x$}; \node[hub] at (y) {$y$};
      \node at (1.92,-1.02) {$\avail$};
    \end{scope}}
  \draw[guide] (5.48,-1.15) -- (5.48,1.32);
\end{tikzpicture}
\figcaption{fig:link}{The sets below each chain give the possible middle colours
at its two ends. Changing the upper right edge from $1$ to $3$ removes
the only common choice. The cross in (b) marks the edge with no available colour.}
\end{diagram}

\step{Longer chains and cycles}
Colour the remaining edges in any order. When colouring $f=uv$, let
$e=xu$ be its neighbour at $u$. If $x$ is a terminal, avoid $F(x,e)$.
Otherwise $d(x)=2$, and we avoid the colour of the other edge at $x$
if already assigned. Impose the analogous restriction from $v$.
Two terminal restrictions would give a chain of length three, already
treated. Thus at most $2+1$ colours are excluded. At each edge between
two vertices of degree two, its two neighbours must differ in colour.
If both were fixed at terminals, the length-three rule ensured this.
Otherwise the later assignment enforces it, also in cycle components.
\end{proof}

\Needspace{10\baselineskip}
\section{Reducing the links to a matching}\label{sec:links}

We first reduce Lemma~\ref{lem:inc} to the case where no two links
share a block. Regard the links as edges of a loopless multigraph
on the blocks.

At one end of a link, temporarily complete the block to three
distinct colours if necessary. Record the colour $a$ of the position
and the unique missing colour $b$ as the state $(a,b)$. A middle
colour may then be either $a$ or $b$. Thus two states $(a,b)$ and
$(c,d)$ are compatible precisely when
\begin{equation}\label{eq:state}
               a\ne c\quad\text{and}\quad
               \{a,b\}\cap\{c,d\}\ne\varnothing.
\end{equation}
\figref{fig:link}(a) gives $(3,4)$ and $(2,3)$, whereas in (b) the right
state is $(2,1)$. Removing temporary positions only relaxes the conditions.

\begin{lemma}\label{lem:links}
Consider a block of size three with given states $(a_i,b_i)$ at
the opposite ends of its links.
\begin{enumerate}
\item With three links, a rainbow colouring satisfying~\eqref{eq:state}
on every link always exists.
\item If there are two links and the third position has a fixed colour
$t$, this is possible unless $b_1=b_2=t$ and $a_1\ne a_2$.
\end{enumerate}
\end{lemma}

\begin{proof}
If our block is to miss $m$, the list for position $i$ is
$\K\setminus\{m,a_i\}$ when $m\in\{a_i,b_i\}$, and $\{b_i\}$ otherwise.

For (i), choose $m$ lying in at least two of the three sets
$\{a_i,b_i\}$, which is possible by counting. If it lies in all
three, each list has size at least two. Thus the lists have distinct
representatives unless all are the same two-element set. In that case all $a_i$ equal some $a\ne m$,
and missing $a$ instead works. If only the first two sets contain
$m$, give position three colour $b_3$. The other two colours can
be distributed unless $a_1=a_2=u\notin\{m,b_3\}$. Now miss $u$
instead. The first two positions accept every colour other than $u$,
so colour position three first.

For (ii), we must have $m\ne t$. If $b_i=t$, compatibility forces
$m=a_i$, and either remaining colour works at $i$. If $b_i\ne t$,
every $m\ne t$ leaves at least one choice at $i$. Indeed, use $b_i$
if it differs from $m$, and otherwise avoid $a_i$. Thus any forced
value of $m$ works unless the two forces disagree. With no forced
value, take $m=a_1$ if $a_1\ne t$, and $m=b_1$ otherwise. Both
remaining colours work at the first position, so colour the second
one first.
\end{proof}

\step{Reduction}
Induct on the number of links, taking the matching case as the base
case to be proved below. Releasing a pair makes both positions free.
If a block has three links, release them and apply induction. Recolour
that block by Lemma~\ref{lem:links}(i). The opposite states are
available even when two links go to the same block.

We may now assume that the maximum link degree is two. Let $X$ meet
two links. If their opposite blocks $Y,Z$ are distinct, release all
pairs at $X$ and put an ordinary pair between the two newly released
link positions in $Y,Z$. Both blocks have size at most three. Apply
induction. The two opposite colours now agree. At the third position
of $X$ copy the colour of its former partner, or choose any colour if
the position is free or temporary. Lemma~\ref{lem:links}(ii) completes
$X$. If the restored third pair is tested, its opposite block was
rainbow under induction because it had a free position. Thus both
blocks are rainbow and~\eqref{eq:test} holds.

If both links go to $Y$, release all pairs at $X$ and $Y$ and apply
induction. Choose the third colours $t_X,t_Y$ as above, taking a common
colour if the third positions were paired together. At $X$ miss a
colour $m\notin\{t_X,t_Y\}$ and put the two remaining colours on its
links. Both states presented to $Y$ now miss $m\ne t_Y$, so
Lemma~\ref{lem:links}(ii) completes $Y$. Restored tested pairs are
safe for the same reason as before. In all three reductions the
number of links decreases and no originally free position acquires a
partner.

\Needspace{7\baselineskip}
\step{The matching case}
From each four-position block with a free position remove one such
position. Pad every block of size less than three to size three with
free positions. Make the blocks vertices, pairs edges, and each free
position an edge to a fresh leaf. We obtain a loopless multigraph $H$
of degrees $1,3,4$. The tested edges form a simple subgraph containing
all edges between vertices of degree four. The links form a matching
$L$ between vertices of degree three. We shall colour each edge outside
$L$ with a single colour and replace each link by a three-edge path,
using the two end colours at the corresponding positions.

It suffices to solve this problem on $H$. Discarding padding can only
decrease the counts. Restore each removed position with the fourth
colour missing from its block. This makes the block rainbow. Across a
tested pair it now contributes at most one of each colour, and the
opposite block contributes at most one if small and at most two if
of size four. These are precisely the limits in~\eqref{eq:test}.

Call a vertex of degree $j$ a $j$-vertex. Once each $3$-vertex sees
three colours and each $4$-vertex sees at least three, the only possible
violations of~\eqref{eq:test} are the following.
\begin{enumerate}
\item A $4$-vertex repeats $r$ on two incident edges and a tested edge
of another colour joins it to a $3$-vertex seeing $r$.
\item Two $4$-vertices both repeat $r$ and are joined by a tested edge
of a different colour.
\end{enumerate}
Indeed a $3$-vertex contributes at most one of each colour and a
$4$-vertex can contribute two only for its unique repeated colour,
on an edge of another colour. We count incidences separately at the
two ends even if a parallel edge contributes at both.

\section{An extremal partial colouring}\label{sec:partial}

Treat links as single edges. Colour some edges of $H$ so that the
coloured edges at each vertex are rainbow. Let $U$ be the set of
uncoloured edges, called \emph{blanks}.
Write $M(x)$ for the set of colours missing at $x$. Call $x$
\emph{full} if $M(x)=\varnothing$. Choose such a colouring $\varphi$ minimising
lexicographically
\begin{equation}\label{eq:rank}
 (|U|,Q,T),\qquad
 \begin{aligned}
 Q&=|\{xy\in U:|M(x)|=|M(y)|=1\}|,\\
 T&=|\{xy\in U:d(x)=d(y)=3\}|.
 \end{aligned}
\end{equation}
Thus we first minimise the number of blanks. Among ties we minimise the
number whose ends each miss just one colour, and finally the number
joining two $3$-vertices.

A Kempe exchange interchanges two colours on one component of the
subgraph they induce. It preserves $U$ and every $|M(x)|$, hence
all three entries of~\eqref{eq:rank}.

\begin{lemma}\label{lem:slide}
Suppose only that $|U|$ is minimum. For a blank $xv$ the sets $M(x)$
and $M(v)$ are disjoint. For any $a\in M(x)$ and $c\in M(v)$ there is
an alternating $a,c$-path joining $x$ to $v$. If $vz$ has colour $a$,
then
\begin{equation}\label{eq:fan}
             M(z)\cap\bigl(M(x)\cup M(v)\bigr)=\varnothing .
\end{equation}
\end{lemma}

\begin{proof}
A common missing colour fills $xv$. If $x,v$ lie in different
$a,c$-components, exchanging at $x$ produces such a colour. Both
vertices have degree one in their common component, so it is a path.

Colour $xv$ with $a$ and erase $vz$. This \emph{slide} preserves $M(v)$
and proves $M(z)\cap M(v)=\varnothing$. If originally $z$ missed some
$b\in M(x)$, then $b\ne a$. In the original colouring the $b,c$-path
from $x$ to $v$ avoids $z$, which is neither endpoint and misses $b$.
Exchanging $b,c$ at $z$ makes it miss $c$ without changing $vz$.
Sliding now allows us to fill $vz$ with $c$, a contradiction.
\end{proof}

\Needspace{6\baselineskip}
\begin{lemma}\label{lem:types}
Under~\eqref{eq:rank} the nontrivial components of the blank subgraph
are of the following types.
\begin{description}
\item[Type I.] A single edge joining two $4$-vertices.
\item[Type II.] A single edge joining a $3$-vertex and a $4$-vertex.
\item[Type III.] A two-edge path on three $4$-vertices.
\end{description}
\end{lemma}

\begin{proof}
A blank at a leaf would make it miss every colour. Parallel blanks
would have at least one $3$-vertex as an endpoint, so their two ends
would miss at least five colours in total. Both cases contradict
Lemma~\ref{lem:slide}. For blanks $xv,xw$ with $v\ne w$, a common
missing colour at $v,w$, paired with any missing colour at $x$, would
force a single alternating path from $x$ to end both at $v$ and at $w$. The three
missing sets are therefore pairwise disjoint, of sizes at least $2,1,1$.
Equality holds throughout, giving type III. So far only minimality of
$|U|$ was used.

For a blank between two $3$-vertices the missing sets partition $\K$.
By~\eqref{eq:fan}, a slide leads to a full $4$-vertex. The resulting
type II blank lowers $T$ without changing~$Q$.
\end{proof}

\begin{diagram}
\begin{tikzpicture}[papergraph]
  \node[panel] at (1.75,1.04) {Type I};
  \node[panel] at (6.04,1.04) {Type II};
  \node[panel] at (11.11,1.04) {Type III};
  \draw[guide] (3.90,-.85)--(3.90,1.15);
  \draw[guide] (8.18,-.85)--(8.18,1.15);
  \foreach \leftend/\rightend in {.90/2.60,5.19/6.89,9.50/12.72}{
    \draw[gap] (\leftend,0) -- (\rightend,0);
    \foreach \angle in {136,-136}
      \draw[secondary,line width=.8pt] (\leftend,0) -- ++(\angle:.86);
    \foreach \angle in {44,0,-44}
      \draw[secondary,line width=.8pt] (\rightend,0) -- ++(\angle:.86);}
  \foreach \v in {.90,9.50}
    \draw[secondary,line width=.8pt] (\v,0) -- ++(-.86,0);
  \draw[secondary,line width=.8pt] (11.11,.75) -- (11.11,-.75);
  \foreach \v/\degree in {.90/4,2.60/4,5.19/3,6.89/4,9.50/4,11.11/4,12.72/4}
    \node[hub] at (\v,0) {$\degree$};
  \node[note] at (1.75,-1.02) {Move the blank};
  \node[note] at (6.04,-1.02) {Choose the repeat};
  \node[note] at (11.11,-1.02) {Use both missing colours};
\end{tikzpicture}
\figcaption{fig:types}{Numbers are degrees in $H$. Solid segments are coloured
edges and dashed lines are blanks. In type III, using both colours missing
at the centre makes the ends repeat distinct colours.}
\end{diagram}

If a type II blank has a parallel tested edge, transfer the latter's
colour to the blank and leave the tested edge blank. This preserves
\eqref{eq:rank} and all missing sets. In particular no link is blank.

\step{Where repetitions can interact}
A vertex that is full just before we fill the blanks cannot repeat a
colour. The next two lemmas restrict the neighbours that may still
cause a conflict at that stage.

\begin{lemma}\label{lem:neighbours}
Suppose $xv$ is blank and $|M(x)|=2$, $|M(v)|=1$. Apart from $x$,
at most one distinct neighbour of $v$ is not full.
\end{lemma}

\begin{proof}
Write $M(x)=\{a,b\}$, $M(v)=\{c\}$, with fourth colour $d$. Let
$z_a,z_b,z_d$ be the corresponding neighbours of $v$.
By~\eqref{eq:fan}, $z_a,z_b$ can miss only $d$. If distinct and both
missing $d$, at most one lies on the $c,d$-path from $v$. Exchanging
$c,d$ in the other component leaves $v$ unchanged and preserves $M(x)$
since $x$ sees both colours. Now one of $z_a,z_b$ misses $c$,
contrary to~\eqref{eq:fan}.

If $z_a$ misses $d$, slide the blank to $vz_a$. Now $z_a$ misses $a,d$,
the new $a$-neighbour $x$ misses $b$, and $v$ still misses $c$.
Applying the preceding argument to the $a,d$-neighbours gives $z_d=x$
or $z_d$ full. The case of $z_b$ is symmetric. This argument uses
only minimality of $|U|$ and permits coincident neighbours.
\end{proof}

\begin{lemma}\label{lem:fork}
For a type III path $vxw$, every neighbour of $v$ or $w$ outside
$\{x,v,w\}$ is full.
\end{lemma}

\begin{proof}
Write $M(x)=\{a,b\}$, $M(v)=\{c\}$ and $M(w)=\{d\}$. A $c,d$-path
joins $v$ to $w$, since otherwise an exchange makes their missing
colours equal, contradicting the disjointness in the proof of
Lemma~\ref{lem:types}. The same holds after any exchanges, with the
current missing colours.

Take $z\notin\{x,v,w\}$ with $vz$ coloured $d$. It cannot miss $c$,
since the path would end at $z$. If it misses $a$, exchange the
$a,c$-path joining $x,v$. This path avoids $z$, so $v$ now misses $a$
and the $d,a$-path from $v$ ends at $z$, although $w$ still misses $d$.
The case of $b$ is symmetric.

If $vz$ has colour $a$ and $z$ is not full, it misses $d$
by~\eqref{eq:fan}. Exchange the $a,d$-path joining $x,w$. This path
avoids $z$, so $vz$ retains colour $a$, now missing at $w$. The
previous paragraph applies. All other cases follow by symmetry.
\end{proof}

\Needspace{9\baselineskip}
\section{Choosing the type I blanks}\label{sec:odd}

For a type I blank $uv$ write $M(u)=\{a\}$, $M(v)=\{b\}$,
$A=\{a,b\}$ and $B=\K\setminus A$. The alternating path from $u$ to
$v$ starts with $b$ and ends with $a$, so together with $uv$ it forms
an odd cycle $C$. No edge incident with $C$ but outside $E(C)$ has a
colour in $A$. We can therefore leave any edge of $C$ blank and colour
the remaining path alternately from $A$ in either order.

\begin{lemma}\label{lem:disjoint}
All vertices of $C$ except the ends of its blank are full. The type I
cycles are pairwise vertex-disjoint. Every alternating path of
Lemma~\ref{lem:slide} for a type II blank avoids them.
\end{lemma}

\begin{proof}
If another vertex of $C$ were not full, moving the blank to an edge
at that vertex would leave it missing at least two colours. The old
ends have no other blanks, and elsewhere the numbers of missing
colours do not decrease. Thus $Q$ would decrease. In particular all
vertices of $C$ have degree four, and moving the blank on $C$ preserves
\eqref{eq:rank}.

For another blank $xy$ of type I or II consider an alternating path
$P$ as in Lemma~\ref{lem:slide}, with colour pair $D$. Neither end
lies on $C$. Suppose $z$ is the first vertex of $C$ met on $P$ from
$x$. The entering edge has colour in $D\setminus A$. If $h\in D\cap A$,
move the blank on $C$ and choose the order so that $z$ misses $h$.
The unchanged initial segment of $P$ must now end at $z$, contradicting
Lemma~\ref{lem:slide} for $xy$.

If $D\cap A=\varnothing$, move the blank on $C$ to an edge at $z$ and
likewise move the blank on $P+xy$ to an edge at $z$. The moves are
compatible since the colour pairs are disjoint. Even for type II, no
edge of colour in $D$ at either end of $xy$ lies outside $P+xy$.
The two new blanks both touch $z$, now missing at least two colours.
At least one old blank contributed to $Q$, and none of the old ends
had any other blank. Again $Q$ decreases.
\end{proof}

\begin{lemma}[Opposite edges]\label{lem:opposite}
If $vu$ is a type I blank and $vz,uw$ have the same colour $s$, then
at least one of $z,w$ is full.
\end{lemma}

\begin{proof}
Write $M(v)=\{a\}$, $M(u)=\{b\}$ and $A=\{a,b\}$. Then $s\notin A$.
The four vertices are distinct by properness and the absence of loops
and of parallel edges between $4$-vertices. Suppose neither $z$ nor
$w$ is full.

If $z$ misses $h\in A$, then $z$ lies off the cycle of $vu$ by
Lemma~\ref{lem:disjoint}. Keep $vu$ blank and choose the alternating
order so that $v$ misses $h$. Recolour $zv$ with $h$, give $vu$ colour
$s$ and erase the colour of $uw$, as in \figref{fig:opposite}.

\begin{diagram}
\begin{tikzpicture}[papergraph]
  \foreach \shift/\titletext in {0/{Before the change},7.64/{After the change}}{
    \begin{scope}[xshift=\shift cm]
      \node[panel] at (2.40,.79) {\titletext};
      \coordinate (z) at (0,0); \coordinate (v) at (1.60,0);
      \coordinate (u) at (3.20,0); \coordinate (w) at (4.80,0);
      \ifdim\shift pt=0pt
        \draw[painted=1] (z)--node[tag=1]{$s$}(v);
        \draw[gap] (v)--(u);
        \draw[painted=1] (u)--node[tag=1]{$s$}(w);
        \node[note] at (1.60,-.64) {$1$};
        \node[note] at (4.80,-.64) {$q$};
      \else
        \draw[painted=2] (z)--node[tag=2]{$h$}(v);
        \draw[painted=1] (v)--node[tag=1]{$s$}(u);
        \draw[gap] (u)--(w);
        \node[note] at (1.60,-.64) {$0$};
        \node[note] at (4.80,-.64) {$q+1$};
      \fi
      \node[note] at (0,-.64) {$p$};
      \node[note] at (3.20,-.64) {$1$};
      \foreach \k in {z,v,u,w} \node[hub] at (\k) {$\k$};
    \end{scope}}
  \draw[implies] (5.58,0) -- (6.86,0);
\end{tikzpicture}
\figcaption{fig:opposite}{The numbers below the vertices count missing
colours, with $p,q\ge1$. The blank moves from $vu$ to $uw$. It contributes
to $Q$ before the move and ceases to do so afterwards.}
\end{diagram}

Properness is preserved. The number of missing colours at $z$ is
unchanged, $v$ is full, $u$ still misses one colour, and $w$ now misses
at least two. Thus the new blank does not contribute to $Q$, and no
other blank enters that count, a contradiction.

By symmetry neither $z$ nor $w$ misses a colour in $A$. Both see $s$,
so both miss just the fourth colour $r$. In the $a,r$-subgraph,
$v,z,w$ have degree one. As the maximum degree is two, some
$t\in\{z,w\}$ lies outside the component of $v$. Exchange $a,r$ in
the component of $t$. This preserves~\eqref{eq:rank}, fixes $v$ and
the two $s$-edges, and leaves $u$ missing $b$ since it saw both
exchanged colours. Now $t$ misses $a$. Apply the first case to this
new extremal colouring, using the cycle determined by $vu$ afresh.
\end{proof}

If $z$ in Lemma~\ref{lem:opposite} has degree three, $w$ is full and lies on
no other type I cycle.
Moving the blank of such a cycle to $w$ would preserve both $s$-edges
and contradict Lemma~\ref{lem:opposite}.

\step{Simultaneous choices}
On a cycle $C$ we intend to choose consecutive vertices and eventually
fill the blank between them with a colour $r\in B$. Both vertices will
repeat $r$. At either chosen vertex $v$, the other cycle edge goes to a
full vertex, and the old edge of colour $r$ is safe by its own colour.
Only the edge $vz$ of colour $s\in B\setminus\{r\}$ needs attention.

Arrange the $2|C|$ choices $(v,r)$ in two cyclic rows, one per
$r\in B$, as in \figref{fig:rows}. If $vz$ is tested, apply these rules.
\begin{enumerate}
\item If $d(z)=3$, forbid $(v,r)$.
\item If $z$ lies on a different type I cycle with the same set $B$,
pair $(v,r)$ with $(z,r)$, counting the pair only once.
\end{enumerate}
These pairs are disjoint since each position considers just one edge.
If two cycles joined by an $s$-edge have different sets $B$, only $s$
is common to both. Within a cycle no chord joins consecutive vertices,
since edges between $4$-vertices are simple.

In either cyclic direction, the successor of a forbidden position is
neither forbidden nor paired.
Indeed, put the blank temporarily between $v$ and its successor, and
apply the observation after Lemma~\ref{lem:opposite} to their $s$-edges.

\begin{lemma}\label{lem:hall}
One can forbid one position of each pair so that on every cycle
some row still contains two consecutive available positions.
\end{lemma}

\begin{proof}
On $C$ let $h_C$ count the initially forbidden positions and $k_C$
those in pairs. Counting also the $h_C$ distinct successors just found
gives
\[
            2h_C+k_C\le 2|C|,\qquad k_C\le 2b_C,
            \quad b_C=|C|-h_C .
\]
\par\Needspace{9\baselineskip}
\noindent Give $C$ a set of $b_C$ tokens. Join each pair to all tokens of its two
cycles in a bipartite graph. For a collection $P$ of pairs, let $X$
be the cycles they meet. Then
\[
        2|P|\le\sum_{C\in X} k_C
               \le 2\sum_{C\in X} b_C=2|N(P)|.
\]
Hall's theorem~\cite{Hall} assigns a distinct token to each pair.
Forbid the position on the cycle owning that token. On $C$ at least
$2|C|-h_C-b_C=|C|$ positions remain. As $|C|$ is odd, a row without
consecutive available positions has at most $(|C|-1)/2$ of them.
Two such rows cannot suffice.
\end{proof}

Choose two consecutive available positions in one row of each cycle.
Move the blanks accordingly and record $r$ for later. By
Lemma~\ref{lem:disjoint} the moves are independent, and all subsequent
type II exchanges avoid the cycles and their incident edges.

\begin{diagram}
\begin{tikzpicture}[papergraph]
  \foreach \dx/\heading in {0/{Initial blank},4.45/{Chosen blank}}{
    \begin{scope}[xshift=\dx cm]
      \node[panel] at (0,2.03) {\heading};
      \foreach \i in {1,...,5}
        \coordinate (p\i) at ({90-72*(\i-1)}:1.32);
      \ifdim\dx pt=0pt
        \draw[gap] (p1)--(p2);
        \drawroute{p2}{p3}{1} \drawroute{p3}{p4}{2}
      \else
        \drawroute{p1}{p2}{1} \drawroute{p2}{p3}{2}
        \draw[gap] (p3)--(p4);
      \fi
      \drawroute{p4}{p5}{1} \drawroute{p5}{p1}{2}
      \foreach \i in {1,...,5} \node[hub] at (p\i) {$v_{\i}$};
    \end{scope}}
  \draw[implies] (1.88,.06)--(2.57,.06);
  \draw[guide] (6.52,-1.40)--(6.52,2.12);
  \node[panel] at (9.43,2.03) {Available repeats};
  \foreach \i in {1,...,5}
    \node at ({7.95+.77*(\i-1)},1.19) {$v_{\i}$};
  \node[note,anchor=east] at (7.49,.48) {$r=3$};
  \node[note,anchor=east] at (7.49,-.26) {$r=4$};
  \draw[guide] (6.94,.86)--(11.45,.86);
  \draw[painted=3] (9.49,.48)--(10.26,.48);
  \foreach \i in {3,4}
    \fill[col3] ({7.95+.77*(\i-1)},.48) circle[radius=3.6pt];
  \foreach \i/\y in {1/.48,2/-.26,4/-.26}
    \draw[ink,fill=white,line width=.85pt]
      ({7.95+.77*(\i-1)},\y) circle[radius=3.45pt];
  \foreach \i/\y in {2/.48,5/.48,1/-.26,3/-.26,5/-.26}
    \node[text=secondary,font=\large] at ({7.95+.77*(\i-1)},\y) {$\times$};
  \node[note] at (9.36,-1.07) {Choose $v_3v_4$ and repeat $3$.};
\end{tikzpicture}
\figcaption{fig:rows}{Moving the blank on a five-cycle with $A=\{1,2\}$.
Crosses mark forbidden choices. The filled circles select $v_3v_4$,
which will later receive colour $3$.}
\end{diagram}

\Needspace{12\baselineskip}
\section{Filling the remaining blanks}\label{sec:II}

\subsection{The effect of expanding a link}
Designate one end of each edge of the matching $L$. Once all blanks
are filled, every $3$-vertex will see three colours. For a link $zy$
of colour $p$ with designated end $z$, let $m$ be the colour then
missing at $z$. Replace $zy$ by a path with colours, in order from $z$,
\begin{equation}\label{eq:expand}
                           (m,p,p).
\end{equation}
The two end colours differ, and the middle colour $p$ occurs on no
other position at either end. This leaves $z$ missing $p$ and the
colour set at $y$ unchanged. Since $L$ is a matching, all these
replacements can be made at once. As \figref{fig:expand} illustrates,
we must account for the new missing colour at the designated end.

\begin{diagram}
\begin{tikzpicture}[papergraph]
  \foreach \start/\length/\missing in {0/2.20/2,6.56/3.86/3}{
    \begin{scope}[xshift=\start cm]
      \coordinate (z) at (0,0); \coordinate (y) at (\length,0);
      \coordinate (a) at (-1.15,.72); \coordinate (b) at (-1.15,-.72);
      \coordinate (c) at ({\length+1.15},.72);
      \coordinate (d) at ({\length+1.15},-.72);
      \drawroute{z}{a}{1} \drawroute{z}{b}{4}
      \drawroute{y}{c}{1} \drawroute{y}{d}{2}
      \ifnum\missing=2
        \drawroute{z}{y}{3}
      \else
        \coordinate (f) at (1.34,0); \coordinate (g) at (2.52,0);
        \drawroute{z}{f}{2} \drawroute{f}{g}{3} \drawroute{g}{y}{3}
        \node[dotvertex] at (f) {}; \node[dotvertex] at (g) {};
      \fi
      \node[hub] at (z) {$z$}; \node[hub] at (y) {$y$};
      \node[note] at (0,-.86) {$M(z)=\{\missing\}$};
      \node[note] at (\length,-.86) {$M(y)=\{4\}$};
    \end{scope}}
  \draw[implies] (3.74,0)--(4.98,0);
\end{tikzpicture}
\figcaption{fig:expand}{Expanding the link at $z$ with $m=2$ and $p=3$.
Only $z$ changes its missing colour. Reading the new path from $y$
gives the pattern of \figref{fig:link}(a).}
\end{diagram}

\subsection{Dependencies among the blanks}
A type II blank has a $3$-vertex at one end and a $4$-vertex at the
other. We can keep the three colours distinct at the former, but the
latter will repeat one colour. We track how this choice affects
neighbouring blanks.

Index the type II blanks as $x_iv_i$, where $d(x_i)=3$. Write
\[
        M(v_i)=\{c_i\},\qquad S_i=M(x_i)\cup\{c_i\},\qquad
        \{\rho_i\}=\K\setminus S_i.
\]
We may prescribe any member of $S_i$ as the new $c_i$. If it differs
from the current value, exchange the two colours on the alternating
path between $x_i$ and $v_i$.
Only the missing sets at those two vertices change, and $S_i$ is
preserved. We shall fill $x_iv_i$ with $r_i\in S_i\setminus\{c_i\}$.
Then $v_i$ repeats $r_i$ and $x_i$ sees three distinct colours.

Draw an arc $i\to j$ for $i\ne j$ if $v_ix_j$ is tested. We claim
\begin{equation}\label{eq:arc}
                   \varphi(v_ix_j)=\rho_i=\rho_j .
\end{equation}
Indeed, a colour from $M(x_i)$ would force $x_j$ to miss at most
one colour by~\eqref{eq:fan}. Thus the edge has colour $\rho_i$.
The two colours at $x_j$ are $c_j,\rho_j$. If the edge has colour
$c_j$, slide the blank from $x_jv_j$ to $x_jv_i$. Now $v_i$ is the
centre of two blanks, with an end $x_j$ missing two colours. This
contradicts the part of Lemma~\ref{lem:types} using only minimality of
$|U|$. This proves~\eqref{eq:arc}, also after any of the exchanges
changing the $c_i$.

By~\eqref{eq:arc}, all arcs leaving $i$ use the same colour at $v_i$,
and all arcs entering $i$ use the same colour at $x_i$. Properness
therefore gives indegree and outdegree at most one. Each component
is a directed cycle or a directed path, possibly a single vertex,
with a common set $S_i=S$ and colour $\rho_i=\rho$. On $i\to j$ we
need $x_j$ to miss $r_i$ after expansion, since the tested edge has
colour $\rho\ne r_i$. If $x_j$ is designated, its link has colour
$c_j$, as the other coloured edge there is the tested edge of colour
$\rho$. Otherwise its final missing colour is the member of $S$
different from $c_j,r_j$. Thus the requirement is
\begin{equation}\label{eq:rule}
 \begin{cases}
       r_i=c_j &\text{if $x_j$ is designated,}\\
       \{r_i,c_j,r_j\}=S &\text{otherwise.}
 \end{cases}
\end{equation}

\Needspace{18\baselineskip}
\subsection{Making the choices}
On a directed cycle choose the $r_i$ from the three colours of $S$
so that consecutive choices differ, including for a cycle of length
two. Each incoming arc then determines $c_j\ne r_j$
by~\eqref{eq:rule}.

On paths we make two backward passes. The distinction matters because
a Kempe exchange can change the colour of an edge at an internal
vertex while preserving its missing set. Let $k$ be the sink of a path.
If $v_k$ has a tested edge to a $3$-vertex $z\ne x_k$, this $z$ is
unique by Lemma~\ref{lem:neighbours}. All edges at $z$ are coloured,
since otherwise $k$ would have a successor. Its missing colour $m_z$
therefore stays fixed throughout the exchanges for type II blanks.

\begin{center}
\small
\renewcommand{\arraystretch}{1.10}
\begin{tabular}{@{}lll@{}}
\toprule
Condition at $v_k$ & Choice of $c_k$ & Choice of $r_k$ after exchanges\\
\midrule
$z$ exists, $m_z=\rho$ & any in $S$ & colour of $v_kz$\\
$m_z\in S$, $z$ undesignated & any in $S\setminus\{m_z\}$ & $m_z$\\
$m_z\in S$, $z$ designated & $m_z$ & colour of the link at $z$\\
No such $z$ & any in $S$ & a choice in $S\setminus\{c_k\}$\\
\bottomrule
\end{tabular}
\end{center}

\step{First pass}
Prescribe $c_k$ from the middle column. Work backwards along each
path. For $i\to j$ choose $c_i\in S\setminus\{c_j\}$ if $x_j$ is
designated, and $c_i=c_j$ otherwise. Now realise all prescribed
$c_i$ on paths and cycles, by exchanges in any order. Each exchange
changes only its own two missing sets. No disjointness between these
exchange paths is needed.

\step{Second pass}
Read the last column using the current edge colours. If $m_z=\rho$,
the colour of $v_kz$ differs from both $\rho$ and $c_k$, so we may
repeat the colour of that edge itself. If $m_z\in S$, then
\eqref{eq:fan} forces $v_kz$ to have colour $\rho$. An undesignated
$z$ keeps $m_z$ missing. For a designated $z$ the link has colour
different from $\rho$ and $m_z=c_k$, and~\eqref{eq:expand} makes $z$
miss exactly that colour. Thus in each of the first three rows
$r_k\in S\setminus\{c_k\}$ and the tested edge to $z$ is safe.

In the last row there are two choices. At this point every $4$-vertex
that will repeat a colour is nonfull. By Lemma~\ref{lem:neighbours}
there is at most one nonfull neighbour of $v_k$ other than $x_k$.
Fix the repeats for type I and for the first three rows. For type III,
assign the two colours now missing at the centre to the two blanks,
one to each.
Process the sinks in the last row in any order, avoiding any repeat
already fixed at this one neighbour. If $i$ is not a sink, $v_i$ already has a second
nonfull neighbour $x_j$ and hence cannot be adjacent to a nonfull
$4$-vertex.

Finally work backwards along each path. On $i\to j$ take $r_i=c_j$
when $x_j$ is designated. Otherwise take the element of
$S\setminus\{c_j,r_j\}$. By the first pass these choices avoid $c_i$
and satisfy~\eqref{eq:rule}.

\step{An example with three blanks}
In \figref{fig:passes}, start at the sink $k$ with $c_k=1$.
Since $x_k$ is undesignated, set $c_j=1$. Since $x_j$ is designated,
we may take $c_i=2$. Suppose $r_k=3$ is available after the exchanges.
By~\eqref{eq:rule}, $r_j$ must be the only member of $S$ other than $1$
and $3$, so $r_j=2$. The designated end instead requires $r_i=c_j=1$.

\begin{diagram}
\begin{tikzpicture}[papergraph]
  \foreach \d/\i in {0/i,3.55/j,7.10/k}{
    \begin{scope}[xshift=\d cm]
      \draw[gap] (0,0)--(1.6,0);
      \node[hub] at (0,0) {$x_{\i}$};
      \node[hub] at (1.6,0) {$v_{\i}$};
      \node[panel] at (.8,.69) {$\i$};
    \end{scope}}
  \foreach \a/\b/\x in {1.90/3.25/2.58,5.45/6.80/6.12}{
    \draw[painted=4] (\a,0)--node[tag=4]{4}(\b,0);
    \draw[implies] ({\x-.86},.69)--({\x+.86},.69);}
  \draw[guide] (-3.25,-.55)--(9.26,-.55);
  \node[anchor=west,note] at (-3.18,-1.07) {First pass};
  \node[anchor=west,note] at (-3.18,-1.81) {Second pass};
  \foreach \x/\i/\c/\r in {.8/i/2/1,4.35/j/1/2,7.90/k/1/3}{
    \node at (\x,-1.07) {$c_{\i}=\c$};
    \node at (\x,-1.81) {$r_{\i}=\r$};}
  \foreach \y in {-1.07,-1.81}{
    \draw[implies] (7.08,\y)--(5.17,\y);
    \draw[implies] (3.53,\y)--(1.62,\y);}
\end{tikzpicture}
\figcaption{fig:passes}{A path $i\to j\to k$ with $S=\{1,2,3\}$ and
$\rho=4$. Only $x_j$ is designated. Both passes run from right to
left. All exchanges take place between the two passes.}
\end{diagram}

\begin{proof}[Completion of the proof of Lemma~\ref{lem:inc}]
Fill all blanks as planned and expand the links by~\eqref{eq:expand}.
Every $3$-vertex sees three distinct colours and every $4$-vertex
sees at least three. We check the two possible violations listed
at the end of \sect{sec:links}. Fullness here refers to the moment
just before filling the blanks.

For a tested edge between $4$-vertices, two type I ends on the same
cycle can both repeat only across the filled edge, which has their
repeated colour. Different cycles are covered by Lemma~\ref{lem:hall}.
A type III end has no nonfull neighbour outside its component by
Lemma~\ref{lem:fork}, and the two ends repeat different colours.
A type II vertex $v_i$ with a second nonfull $3$-neighbour has no
nonfull $4$-neighbour. All remaining possible conflicts involving
type II were avoided at the sinks in the last row.

For a tested edge between a $3$-vertex and a $4$-vertex, a type I
repeat is safe by the directly forbidden positions. Type III ends have
no $3$-neighbours. At $v_i$ of type II the only possible tested edge
to $x_i$ is the one filled with $r_i$, by our choice of the blank among
parallel edges. Every other tested edge to a $3$-vertex is covered by
\eqref{eq:rule} or the sink choices, including the effect of expansion.
This proves the matching case and hence the lemma.
\end{proof}

\Needspace{18\baselineskip}
\section{Locally finite graphs}\label{sec:local}

\begin{corollary}\label{cor:local}
Theorems~\ref{thm:main} and~\ref{thm:plus} hold for all locally finite
simple graphs.
\end{corollary}

\begin{proof}
Let $G$ be locally finite and admissible. With $\K$ discrete,
$\K^{E(G)}$ is compact by Tychonoff's theorem. Each edge or vertex
condition involves only finitely many coordinates and thus defines
a closed set. It suffices to meet finitely many conditions at a time.

Let $S$ consist of the endpoints of the selected edges and the vertices
with selected conditions. Put
$T=S\cup\bigcup_{v\in S}N_G(v)$. To $G[T]$ add four new vertices and
complete them together with $T\setminus S$ to a clique. This finite
graph keeps all incidences at vertices of $S$ unchanged, and every
vertex outside $S$ now has degree at least three. Any edge joining degrees one and two
would therefore lie inside $S$, where degrees agree with those in $G$. Hence the new graph is admissible. Keep
the prescriptions and the bounds $q_v$ on $S$. Elsewhere use no
prescriptions and take $q_v=\lceil d(v)/3\rceil$ where needed.
Apply Theorem~\ref{thm:plus}
and retain the colours on the edges incident with $S$. Extending
arbitrarily to the other edges of $G$ satisfies every selected condition.
\end{proof}

\section*{Formal verification}
The formal proofs use Lean~4.24.0~\cite{Lean} and mathlib~v4.24.0~\cite{Mathlib}.
The file \texttt{anc/lean/Article.lean} states the main results
with colours numbered from $0$ to $3$.
\par\smallskip
\begin{center}
\small
\renewcommand{\arraystretch}{1.12}
\begin{tabular}{@{}ll@{}}
\toprule
Result & Lean declaration\\
\midrule
Theorem~\ref{thm:main} and its converse & \texttt{Article.four\_colours}\\
Sharpness on $K_{1,4}$ & \texttt{Article.sharp}\\
Theorem~\ref{thm:plus} & \texttt{Article.prescribed}\\
Corollary~\ref{cor:local}, four colours & \texttt{Article.locally\_finite}\\
Corollary~\ref{cor:local}, prescribed sets & \texttt{LocalMajority.locally\_finite\_requests}\\
\bottomrule
\end{tabular}
\end{center}
\smallskip
The finite statements use the open edge neighbourhood in~\eqref{eq:goal}.
For locally finite graphs the formalisation indexes the incidences
at a vertex by its neighbours.

The Lean kernel and an adapted version of Lean4Lean~\cite{L4L} each
rechecked the same $9\,680$ declarations, including dependencies.
The five results above use only the axioms \texttt{propext},
\texttt{Classical.choice} and \texttt{Quot.sound}.
See \texttt{anc/README.md} for instructions and \texttt{anc/logs/}
for the verification records.

\section{Potential applications}\label{sec:uses}

\step{Allocating parcel routes}
Suppose a delivery company can assign each route to any of four
carriers. Represent depots by vertices and routes by undirected
edges, with at most one route per pair of depots. Assume that the
resulting graph is admissible.

For a route $e$, consider all \emph{other} routes serving either of
its depots. By Theorem~\ref{thm:main}, the company can assign carriers
so that if one becomes unavailable, at most $\lfloor |N(e)|/2\rfloor$
of these routes need a new carrier. The same assignment works for
every route and every carrier.

The company may want different carriers for routes in the same
dispatch window. At a depot serving $d\ge5$ routes, we may specify
up to $\lceil d/3\rceil$ disjoint groups of at most three routes each,
one per window. In \figref{fig:parcels} the two hubs have degrees
seven and five, so Theorem~\ref{thm:plus} permits three such groups
at $A$ and two at $B$.

\begin{diagram}
\begin{tikzpicture}[papergraph]
  \coordinate (A) at (-1.55,0); \coordinate (B) at (1.55,0);
  \foreach \i/\y/\colour in {1/1.95/1,2/1.17/2,3/.39/1,4/-.39/2,5/-1.17/1,6/-1.95/3}{
    \draw[painted=\colour] (A) -- node[pos=.71,tag=\colour]{\colour} (-4.64,\y);
    \node[dotvertex] at (-4.64,\y) {};
    \node[anchor=east] at (-4.73,\y) {$a_{\i}$};}
  \foreach \i/\y/\colour in {1/1.68/1,2/.56/3,3/-.56/1,4/-1.68/2}{
    \draw[painted=\colour] (B) -- node[pos=.71,tag=\colour]{\colour} (4.64,\y);
    \node[dotvertex] at (4.64,\y) {};
    \node[anchor=west] at (4.73,\y) {$b_{\i}$};}
  \drawroute{A}{B}{4}
  \node[above] at (0,.16) {$e$};
  \node[major] at (A) {$A$}; \node[major] at (B) {$B$};
  \foreach \y in {1.56,0,-1.56}
    \draw[secondary,line width=.7pt]
      (-5.43,{\y+.61}) --++ (-.14,0) --++ (0,-1.22) --++ (.14,0);
  \foreach \y in {1.12,-1.12}
    \draw[secondary,line width=.7pt]
      (5.43,{\y+.78}) --++ (.14,0) --++ (0,-1.56) --++ (-.14,0);
  \node[anchor=east,text=col4] at (-5.61,1.56) {$+\,e$};
  \node[anchor=west,text=col4] at (5.61,1.12) {$+\,e$};
\end{tikzpicture}
\figcaption{fig:parcels}{A parcel network with eleven routes. Numbers
denote carriers. Each bracket groups two routes, and the top group at
each depot also includes $e$. Every group uses distinct carriers.}
\end{diagram}

Route $e$ belongs to the group $\{e,a_1,a_2\}$ at $A$ and to
$\{e,b_1,b_2\}$ at $B$. Its carrier must therefore differ from those
of all four feeder routes. Among the ten neighbours of $e$, carriers
$1,2,3,4$ serve $5,3,2,0$ routes, respectively. Carrier~$1$ attains
the bound of five. The guarantee concerns the number of routes.
It does not bound parcel volume or account for spare capacity.

\step{Assigning match reports}
In a ten-club round robin, each pair meets once. Assign the reports
to four editorial desks. Divide each club's nine matches into three
successive groups of three. With $q_v=3$, Theorem~\ref{thm:plus}
assigns three different desks to each group. A desk thus covers at most
three matches per club. Of the sixteen other matches involving either
club in a given fixture, it covers at most six, or at most four if
it covers that fixture itself.

\Needspace{30\baselineskip}
\section*{AI use declaration}
OpenAI's ChatGPT and Codex assisted in formalising the proofs in Lean~4
and polishing the manuscript. In Sections~\ref{sec:partial}--\ref{sec:II} they proposed
and developed proof steps including the classification of blank
components, the exchange in Lemma~\ref{lem:opposite}, the application
of Hall's theorem in Lemma~\ref{lem:hall}, and the two backward passes
for type~II blanks.

\end{document}